\documentclass[11pt,a4paper,leqno]{article}
\usepackage[T1]{fontenc}
\usepackage{lmodern}
\usepackage{amsmath,amssymb,amsthm}
\usepackage[a4paper,margin=25mm]{geometry}
\usepackage[hidelinks]{hyperref}
\hypersetup{pdftitle={A short proof of the lower bound for disconnection by simple random walk}}

\newtheorem{theorem}{Theorem}
\newtheorem{corollary}[theorem]{Corollary}
\theoremstyle{remark}

\newcommand{\Zd}{\mathbb Z^d}
\newcommand{\Rd}{\mathbb R^d}
\newcommand{\Iu}{\mathcal I^u}
\newcommand{\Vac}{\mathcal V}
\newcommand{\Pu}{\mathbb P^u}
\newcommand{\conn}[1]{\mathrel{\overset{#1}{\leftrightarrow}}}
\newcommand{\nconn}[1]{\mathrel{\overset{#1}
{\nleftrightarrow}}}
\newcommand{\discCap}{\operatorname{cap}}
\newcommand{\bcap}{\discCap_{\Rd}}
\newcommand{\ed}{\tilde{e}_D}
\newcommand{\ANg}{\widetilde A_N}
\title{A short proof of the lower bound for\\
disconnection by simple random walk}
\author{Xinyi Li\thanks{Beijing International Center for Mathematical Research, Peking University. \href{mailto:xinyili@bicmr.pku.edu.cn}{xinyili@bicmr.pku.edu.cn}}}
\begin{document}
\maketitle
\vspace{-0.5cm}
\begin{abstract}
We give a short proof of the sharp asymptotic lower bound for the probability that the trace of
simple random walk on $\Zd$, $d\ge3$, disconnects a macroscopic body from infinity.
We deduce this bound from the corresponding lower bound for random interlacements~\cite{LiSz}
by comparing the excursions of interlacement trajectories entering a box with those of
a single walk and then letting the interlacement level tend to zero.
\end{abstract}
\vspace{0.5cm}

We consider simple random walk on $\Zd$, $d\ge3$. 
We denote by $X$ the canonical process, by $P_x$ its law when starting from
$x\in\Zd$, and by $\Vac=\Zd\setminus X_{[0,\infty)}$ the complement of its
trace. Let $K$ be a non-empty compact subset of $\Rd$ and consider its discrete
blow-up
\begin{equation}\label{eq:blowup}
  K_N=\{x\in\Zd : d_\infty(x,NK)\le1\},\qquad N\ge1.
\end{equation}
For $V\subseteq\Zd$, we write $A\conn{V}B$ when there is
a nearest-neighbour path in $V$ connecting $A$ to $B$, and $A\nconn{V}B$ when such a path does not exist, with similar notation
for connection to/disconnection from infinity.
Write $B_\infty(x,r)=\{y\in\Zd : |y-x|_\infty\le r\}$ for the closed lattice box.
For $E\subseteq\Zd$, its inner boundary is
$\partial_{\rm i}E=\{x\in E:x\sim y\text{ for some }y\notin E\}$, where
$x\sim y$ means that $x$ and $y$ are nearest neighbours.

Let $u_{**}$ stand for the strong non-percolation threshold for the vacant set of random interlacements, a model of Poisson clouds of doubly infinite random walk trajectories (modulo time shift), first introduced by Sznitman \cite{SzRI}.
Write $\Iu$ for the range of random interlacements at level $u\ge0$,
$\Vac^u=\Zd\setminus\Iu$ for the vacant set, and $\Pu$ for their law.
In~\cite[(0.2)]{SS}, $u_{**}$ is defined as the infimum of the levels $u$ for which
the probability of a vacant connection from $B_\infty(0,N)$ to
$\partial_{\rm i}B_\infty(0,2N)$ is $o(N^{-\alpha})$ for some $\alpha>0$.
Equivalently, by~\cite[Theorem~0.1]{SS},
\[
u_{**}=\inf\Big\{u>0 : \exists\,c,\rho>0\ \ \forall\, N\ge1,\quad
\Pu\big[0\conn{\Vac^u}\partial_{\rm i}B_\infty(0,N)\big]\le e^{-cN^\rho}\Big\}.
\]
We refer readers to \cite{DRS} for a general introduction to random
interlacements.

\begin{theorem}[Slightly stronger version of {\cite[Theorem~0.1]{Li}}]\label{thm:1}
Let $R>0$ satisfy $K\subset(-R,R)^d$. Put $D=B_\infty(0,RN)$ and
$A_N=\{K_N\nconn{\Vac}\partial_{\rm i}D\}$. Then
\begin{equation}\label{eq:main}
  \liminf_{N\to\infty}\frac{1}{N^{d-2}}\log P_0[A_N]
  \ge -\frac{u_{**}}{d}\,\bcap(K),
\end{equation}
where $\bcap(K)$ stands for the capacity of $K$ for standard Brownian motion
with generator $\frac12\Delta$.
\end{theorem}
For all large $N$, $A_N\subseteq\{K_N\nconn{\Vac}\infty\}$, so~\eqref{eq:main}
also gives the lower bound of~\cite[Theorem~0.1]{Li} for disconnection from infinity.

The introduction of~\cite{Li} surveys the earlier work on the disconnection problem. We now briefly discuss the development of this problem since the publication of \cite{Li}.
Sznitman~\cite{SzDisc} obtained an upper bound for disconnection from the
enclosing boundary in terms of $\bar u$ when $K$ is a box.
Nitzschner and Sznitman~\cite{NS} subsequently extended these bounds to general compact sets by estimating
the capacity of porous interfaces. Their upper bound involves $\bcap(K^\circ)$,
where $K^\circ$ is the interior of $K$.
Duminil-Copin, Goswami, Rodriguez, Severo
and Teixeira~\cite[Theorem~1.2 and (1.21)]{DGRST} proved a sharp phase transition
for the vacant set. In particular, they identified $u_{**}$ with $\bar u$ and
$u_*$, where $\bar u$ is the strong percolation threshold and $u_*$ the
percolation threshold of the vacant set. This equality also removes the
critical-level hypothesis in Chiarini and Nitzschner~\cite[Corollary~4.2]{CNProfile},
who identified the limiting interlacement occupation density conditioned on
disconnection for $0<u<u_*$ when $K^\circ\ne\varnothing$ and
$\bcap(K^\circ)=\bcap(K)$.

Since $(NK)\cap\Zd\subseteq K_N$, the upper bound of~\cite[Corollary~4.4]{NS}
applies to $P_0[A_N]$. Combining it with~\eqref{eq:main} and
$\bar u=u_*=u_{**}$ gives the following corollary.
\begin{corollary}\label{cor:sharp}
Under the assumptions of Theorem~\ref{thm:1}, if $\bcap(K^\circ)=\bcap(K)$, then
\[
  \lim_{N\to\infty}N^{2-d}\log P_0[A_N]
  =-\frac{u_{**}}{d}\,\bcap(K).
\]
\end{corollary}

Much of the original proof~\cite{Li} is devoted to constructing an explicit
tilted walk under which disconnection occurs with high probability. Up to a
deterministic time, the walk has jump rates proportional to $h_N(y)/h_N(x)$
from $x$ to a neighbour $y$, so its reversible measure is proportional to
$h_N^2$. Here $h_N$ is a compactly supported approximation of the
equilibrium potential on scale $N$. The tilted walk makes enough excursions into mesoscopic boxes surrounding $K_N$
that, in each box, its trace can be coupled to contain the trace of
interlacements at a level above $u_{**}$ with high probability. The
stretched exponential bound on vacant connections from the centre of each
box to its boundary then gives disconnection after a union bound over the
centres~\cite[Section~5]{Li}. The layer of mesoscopic boxes used there can be chosen inside $D$.
The entropy estimate of~\cite[Proposition~2.13]{Li} and Corollary~\ref{cor:sharp}
show that the tilted walk realizes disconnection at the optimal exponential cost
$u_{**}\bcap(K)N^{d-2}/d$ when $\bcap(K^\circ)=\bcap(K)$. The same
construction gives a way to produce a prescribed
occupation profile at a cost controlled by the Dirichlet energy of its square root.
Chiarini and Nitzschner~\cite{CNBulk} adapted this construction to
prove sharp bulk-deviation bounds for local functions of the occupation times,
including the cost of visiting a prescribed fraction of a large box. For
complete coverage, Li, Shi and Xu~\cite[(0.11)]{LSX} describe how a tilt gives
a lower bound $\exp\{-C N^{d-2}\log N\}$ for the probability that the
infinite walk visits every site of a cube of side $N$. Bouchot~\cite{BouchotCoupling}
studied a related walk confined by the principal Dirichlet eigenfunction of
a domain. He coupled its trace in the interior with tilted interlacements
and used this coupling to obtain cover-time asymptotics for interior
subsets~\cite{BouchotCover}. 

In this work, we give a short proof of Theorem \ref{thm:1}. The key idea is to replace the Poisson number of interlacement
trajectories entering a box by a geometric number, compare their successive
excursions with those of a single walk, and let $u\downarrow0$. With the
interlacement lower bound from \cite{LiSz} as input, this comparison gives a short proof
suitable for a lecture on random interlacements.

\begin{proof}[Proof of Theorem \ref{thm:1}]
With $R$, $D$ and $A_N$ as in the theorem, let
\begin{equation}\label{eq:events}
  A_N^u=\{K_N\nconn{\Vac^u}\partial_{\rm i}D\}.
\end{equation}
For large $N$, $K_N\subset D\setminus\partial_{\rm i}D$, so $A_N$ and
$A_N^u$ depend only on the respective traces in $D$. For $0<u<u_{**}$,
the finite-box lower bound is stated in~\cite[(1.5)]{SzDisc} for boxes
and in~\cite[(1.3)]{CNProfile} for compact sets with non-empty interior.
To apply the latter, put $K^\delta=\{x\in\Rd:d_\infty(x,K)\le\delta\}$.
For small $\delta>0$, $K^\delta\subset(-R,R)^d$ and $K^\delta$ has non-empty
interior. For $N\delta\ge1$, $K_N\subseteq(NK^\delta)\cap\Zd$, so disconnection
of the latter set implies $A_N^u$. As $\delta\downarrow0$, $K^\delta\downarrow K$
and $\bcap(K^\delta)\downarrow\bcap(K)$ by continuity from above. We obtain
\begin{equation}\label{eq:interlacement-lower}
  \liminf_{N\to\infty}\frac{1}{N^{d-2}}\log\Pu[A_N^u]
  \ge -\frac{1}{d}(\sqrt{u_{**}}-\sqrt u)^2\,\bcap(K).
\end{equation}

We now compare the probabilities of $A_N$ and $A_N^u$.
Write $U=B_\infty(0,LRN)$ for an integer $L\ge2$ to be chosen. Thus
$\partial_{\rm i}U$ consists of the sites of $U$ adjacent to $U^c$, and
$\partial U$ consists of the sites of $U^c$ adjacent to $U$. Let $H_D$ be the entrance time in $D$, and $T_U$ the exit
time from $U$. Write $e_D$ for the equilibrium measure of $D$, $\discCap(D)$ for
its total mass, and $\ed=e_D/\discCap(D)$. For $z\notin D$ and $y\in D$, set
\begin{equation}\label{eq:entrance}
  k(z,y)=P_z[H_D<\infty,\ X_{H_D}=y],\qquad q(z)=P_z[H_D<\infty].
\end{equation}
For large  $L$, now kept fixed, one has, with $c_1>0$ and $q<1$
independent of $N$,
\begin{equation}\label{eq:kernel-bounds}
  k(z,y)\ge c_1\ed(y),\qquad q(z)\le q,
  \qquad z\in\partial U,\ y\in D.
\end{equation}
Indeed, for each $y\in D$, the Harnack inequality
\cite[Theorem~6.3.9]{LL} makes the values of $k(\cdot,y)$ on
$\partial_{\rm i}U\cup\partial U$ comparable, uniformly in $N$ and $y$, with constants depending on $L$.
The sweeping identity $\sum_{w\in\partial_{\rm i}U}e_U(w)k(w,y)=e_D(y)$
\cite[(1.18)]{LiSz} and the bound $\discCap(U)/\discCap(D)\le c(L)$ yield the first
inequality. Since $D$ lies in the closed Euclidean ball of radius $\sqrt d\,RN$,
monotonicity of capacity and~\cite[Proposition~6.5.2]{LL} give
$\discCap(D)\le c(RN)^{d-2}$. The last-exit formula~\cite[(1.15)]{LiSz} and
the Green function bound~\cite[Theorem~4.3.1]{LL} now yield
$q(z)\le c\,\discCap(D)((L-1)RN)^{2-d}\le c(L-1)^{2-d}$.
By the strong Markov property at $T_U$ and at the subsequent entrance in $D$,
monotonicity in the trace and~\eqref{eq:kernel-bounds} yield
\begin{equation}\label{eq:start}
  P_0[A_N]\ge c_1P_{\ed}[A_N].
\end{equation}

By the finite-set description of interlacements
\cite[Proposition~1.3]{SzRI} (see also~\cite[Chapter~6]{DRS}), under $\Pu$ the
set $\Iu\cap D$ has the law of the union of the traces in $D$ of $J$
independent walks with law $P_{\ed}$, where $J$ is independent of the walks
and has Poisson law with parameter 
\begin{equation}\label{eq:lambda}
\lambda=u\discCap(D).
\end{equation}
On an auxiliary
probability space with probability $Q$, consider a sequence of such independent
walks and an independent geometric variable $G$ with
\begin{equation}\label{eq:geometric}
  Q[G=n]=(1-s)s^{n-1},\qquad n\ge1,\quad 0<s\le1/2.
\end{equation}
If $\ANg$ is the event that the union of the traces of the first $G$ walks
disconnects $K_N$ from $\partial_{\rm i}D$, then
\begin{equation}\label{eq:poisson-comparison}
  \Pu[A_N^u]\le e^{\lambda/s}Q[\ANg].
\end{equation}
Indeed, the empty trace does not disconnect $K_N$ from $\partial_{\rm i}D$,
and the exponential series gives
$e^{-\lambda}\lambda^n/n!\le e^{\lambda/s}(1-s)s^{n-1}$ for $n\ge1$.

For each walk we record its successive excursions from $D$ to the exterior
of $U$, starting at time zero and then at each return to $D$ after an exit
from $U$. Denote by $M$ the number of such excursions for a single walk.
By the strong Markov property and~\eqref{eq:kernel-bounds},
\begin{equation}\label{eq:tail}
  P_{\ed}[M\ge m]\le q^{m-1},\qquad m\ge1.
\end{equation}
Compare the excursions of the first $G$ walks under $Q$, taken in the order
of the walks, with the excursions of a single walk under $P_{\ed}$. By the
memoryless property of $G$, whenever a walk does not return to $D$ after an
excursion, a new walk with initial law $\ed$ is started with probability $s$.
Thus, after an excursion ending at $z\in\partial U$, the sub-probability
distribution of the next entrance point in $D$ has kernel
\begin{equation}\label{eq:restart}
  k(z,y)+s(1-q(z))\ed(y)
  \le (1+s/c_1)k(z,y),\qquad y\in D,
\end{equation}
by~\eqref{eq:kernel-bounds}. The probability of no further excursion is
$(1-s)(1-q(z))\le1-q(z)$. Under both laws the first entrance point has law
$\ed$, and an excursion starting at $y$ has the law of $X_{\cdot\wedge T_U}$ under
$P_y$. The excursions account for the entire trace in $D$. For a record of exactly $m$ excursions, with the walk labels omitted,
there are $m-1$ further entrances and one final stop. By~\eqref{eq:restart},
its law under $Q$ is bounded by $(1-s)(1+s/c_1)^{m-1}$ times its law for
a single walk. Summing over $m$ on the disconnection event gives
\begin{equation}\label{eq:excursion-comparison}
  Q[\ANg]\le E_{\ed}\!\left[(1+s/c_1)^M\mathbf 1_{A_N}\right].
\end{equation}

Choose $s=c_2\sqrt u$, where $0<u<\min(1,u_{**})$ and
$0<c_2<\min(1/2,-c_1\log q)$. By~\eqref{eq:tail},
\begin{equation}\label{eq:moment}
  E_{\ed}\!\left[(1+s/c_1)^{M/\sqrt u}\right]
  \le E_{\ed}\!\left[e^{c_2M/c_1}\right]\le c.
\end{equation}
Put $a=\sqrt u$. Applying H\"older's inequality with exponents $1/a$
and $1/(1-a)$ to~\eqref{eq:excursion-comparison} gives
\[
Q[\ANg]\le
\left(E_{\ed}\!\left[(1+s/c_1)^{M/a}\right]\right)^a
P_{\ed}[A_N]^{1-a}
\le c^a P_{\ed}[A_N]^{1-a},
\]
where the last inequality follows from~\eqref{eq:moment}. By~\eqref{eq:start},
$P_{\ed}[A_N]\le c_1^{-1}P_0[A_N]$. It remains to bound the Poisson factor
in~\eqref{eq:poisson-comparison}. By~\eqref{eq:lambda} and $s=c_2\sqrt u$,
\[
\frac{\lambda}{s}=\frac{\sqrt u}{c_2}\,\discCap(D)
\le c(R)\sqrt u\,N^{d-2}.
\]
Substituting these bounds into~\eqref{eq:poisson-comparison} yields
\begin{equation}\label{eq:transfer}
  \Pu[A_N^u]\le c\exp\{c\sqrt u\,N^{d-2}\}\,P_0[A_N]^{1-\sqrt u},
\end{equation}
with constants independent of $u$ and $N$. Fix $u$ and take logarithms
in~\eqref{eq:transfer}. After division by $N^{d-2}$, the constant prefactor
contributes $o(1)$. Taking the lower limit as $N\to\infty$ and
applying~\eqref{eq:interlacement-lower} gives
\[
 (1-\sqrt u)\liminf_{N\to\infty}\frac{1}{N^{d-2}}\log P_0[A_N]
 \ge -\frac{1}{d}(\sqrt{u_{**}}-\sqrt u)^2\,\bcap(K)-c\sqrt u.
\]
Letting $u\downarrow0$ now yields~\eqref{eq:main}.
\end{proof}

\medskip
{\bf AI Statement}: The development of the key idea in this work benefited from discussions with commercial large language models. The author takes full responsibility for the correctness of this work.

\end{document}